\documentclass[a4paper,12pt]{amsart}
\usepackage[utf8]{inputenc}
\usepackage[protrusion=true,expansion=true]{microtype}
\usepackage{amsmath,amssymb}
\usepackage{enumerate}
\usepackage{cite}
\newtheorem{theorem}{Theorem}[section]
\newtheorem*{theo}{Theorem}

\theoremstyle{definition}
\theoremstyle{remark}
\def\d{\partial}\def\a{\alpha}\def\b{\beta}\def\l{\lambda}\def\e{\varepsilon}\def\s{\sigma}
\def\Ot{\mathcal O}\def\CM{\mathbb{C}}\def\RM{\mathbb{R}}\def\TM{\mathbb{T}}
\title{Isochronous KAM tori}
\author{Mauricio Garay and Duco van Straten}
\begin{document}
\begin{abstract} Under Rüssmann's non-degeneracy assumption, the KAM theorem gives a positive measure set of invariant tori of a Hamiltonian system, stable under perturbation. It is a complex and delicate theorem. The aim of this note is to show that, in the degenerate case, the existence of invariant tori close to a Diophantine invariant torus is easily proved by following the classical scheme introduced by Arnold and Moser for the linearisation of vector fields on the torus.
\end{abstract}
\maketitle

\section*{Introduction}
We consider the cotangent bundle of the torus $T^*\TM^d$, with Darboux coordinates $(q,p)\in\TM^d\times\RM^d$ and symplectic form $\sum_i dp_i\wedge dq_i$. Let $I$ be the ideal generated by $p_1,\dots,p_d$ in the ring of real analytic germs along $T_0=\TM^d\times\{0\}$. Let $H$ be such a germ with
\[H\equiv(\a|p)\pmod{I^2},\]
so that $T_0$ is an invariant torus with frequency $\a$. Here $(\cdot|\cdot)$ denotes the Euclidean scalar product of $\RM^d$. If the vector $\a\in\RM^d$ is \emph{Diophantine}, that is, if there exist $\gamma,\tau>0$ such that $|(k|\a)|\geq\gamma|k|^{-\tau}$ for all $k\in\mathbb Z^d\setminus\{0\}$, then $H$ admits a Birkhoff normal form: there exist a symplectic map $\widehat\psi$, defined in the formal neighbourhood of the zero section $\{p=0\}$, and a unique formal power series $B=B(p)$ such that $H\circ\widehat\psi=B$. The gradient $\b$ of $B$ is called the \emph{formal frequency map}.

Put $V:=\mathrm{Span}\{\d^J\b(0),\ J\neq0\}\subset\RM^d$. We say that the system is \emph{degenerate} if $V\neq\RM^d$. In this case, for $n\in V^\perp$, the function $B(p)-(\a|p)$ depends only on the orthogonal projection of $p$ onto $V$, hence $\b(tn)=\b(0)=\a$: the system is isochronous along the line $\RM n$. In this note, we prove the following theorem.
\begin{theo} If the system is degenerate then, for any $n\in V^\perp\setminus\{0\}$, there exist $\e>0$ and a real analytic family $(T_t)_{|t|<\e}$ of Lagrangian invariant tori with frequency $\a$, with $T_t$ close to $\{p=tn\}$.
\end{theo}
If the system is not degenerate, the KAM theorem in the version given by Rüssmann asserts that the torus $T_0$ is accumulated by invariant tori whose union has positive measure~\cite{Russmann_degeneracy}. Combining these two results, we therefore obtain that a Diophantine invariant torus is never isolated.

In his original note, Kolmogorov proved the existence of an isochronous family under non-degeneracy conditions~\cite{Kolmogorov_KAM}. Two ideas make this assumption unnecessary and will be used in the proof:
\begin{enumerate}[{\rm 1)}]
\item the introduction by Arnold of a counter term~\cite{Arnold1961};
\item the discovery by Moser that, for isochronous systems, Newton's method converges~\cite{Moser_Pisa_2}.
\end{enumerate}

\section*{Historical remarks}
In a paper submitted in 2010 to the Bulletin de la Société Mathématique de France, the first author stated, as an obvious fact, that Kolmogorov's theorem extends to isochronous families~\cite[Proposition 2]{EVE}. In 2013, Eliasson, Fayad and Krikorian announced the same result in a preprint~\cite{EFK_arxiv}. There, it is derived from a proposition~\cite[Proposition 4.2]{EFK_arxiv} whose key point for the degenerate case, the holomorphy of the counter term with respect to the parameters, is presented as obvious. In the paper published in 2015~\cite[Theorems A, B]{eliasson2015around}, the proof of this proposition is only sketched: ``the complete proof will be given elsewhere''~\cite[section~8]{eliasson2015around}. To our knowledge, it has never appeared. In this note, we show that this theorem, even if it was not formally contained in the literature, is a simple variant of results which are. We therefore claim no originality: the arguments of the proof are entirely classical and well known to specialists~\cite{Kolmogorov_KAM,Arnold_KAM,Moser_Pisa_2,Zehnder_implicit,Zehnder_implicit2,Bost_KAM,Fejoz_KAM}.

\section{Reduction to an implicit function theorem}
\subsection{Statement of the theorem}
We formulate Zehnder's implicit function theorem~\cite{Zehnder1974implicit,Zehnder_implicit,Zehnder_implicit2} in the language of Kolmogorov chains. A decreasing family $(E_t)_{t>0}$ of Banach spaces contained in a locally convex space $E$ is a \emph{Kolmogorov chain} if the inclusions $E_t\subset E_s$, $s<t$, have norm $\le1$ and $E=\bigcup_tE_t$. A map $f:E\to F$ between Kolmogorov chains is \emph{local} if $f(E_t)\subset F_s$ for $s<t$ and if there is a \emph{local factor} $M(s,t)=Cs^{-a}(t-s)^{-b}$, $a,b\ge0$, such that $|f(x)|_s\le M(s,t)(1+|x|_t)$; for a map linear in $\xi$, we require $|f(x,\xi)|_s\le M(s,t)(1+|x|_t)|\xi|_t$. It is \emph{$C^2$-local} if its first two derivatives are local.

Let $E,F,G$ be Kolmogorov chains, $U=\{\mu\in E:\exists t,\ |\mu|_t<1\}$, $W=\{x\in F:\exists t,\ |x|_t<1\}$, and $f:U\times W\to G$ a map with $f(0,0)=0$. A \emph{quasi-inverse} of $D_xf$ is a local map $L:U\times W\times G\to F$, linear in the last variable, such that, for some local factor $M$,
\[|z-D_xf(\mu,x)\,L(\mu,x)z|_s\le M(s,t)\,|z|_t\,|f(\mu,x)|_t .\]
\begin{theorem}[{\cite[Theorem 1.8]{Fpoint}}]\label{T::Zehnder} If $f$ is $C^2$-local and $D_xf$ admits a quasi-inverse, then there exist a neighbourhood $U'\subset U$ of $0$ and a map $g:U'\to F$ such that $f(\mu,g(\mu))=0$.
\end{theorem}
The solution is the limit of the Newton iterates $x_{n+1}=x_n-L(\mu,x_n)f(\mu,x_n)$, $x_0=0$, which converge uniformly in $\mu$; consequently, if $f$ and $L$ are holomorphic in $\mu$, so is $g$.

\subsection{Function spaces}
The sets
\[A_\s:=\{(q,p)\in T^*\TM^d\otimes\CM\;|\;|\mathrm{Im}\,q_j|<\s,\ |p_j|<\s\},\qquad\s>0,\]
form a fundamental system of complex neighbourhoods of the zero section $T_0$. We denote by $\Ot_\s$ the Banach space of real holomorphic functions bounded on $A_\s$, with the sup norm. The union $\Ot:=\bigcup_\s \Ot_\s$ is the space of real analytic germs along $T_0$; it is an $LB$-space. Likewise, analytic functions on the torus form the union of the Banach spaces $\Ot'_\s$ of real holomorphic functions bounded on
\[D_\s:=\{q\in\TM^d\otimes\CM\;|\;|\mathrm{Im}\,q_j|<\s\}.\]
We denote by $\langle g\rangle$ the mean value of a function $g\in \Ot'_\s$ over the real torus, by $\Ot'_{\s,0}\subset \Ot'_\s$ the subspace of functions with zero mean, and by $\Ot^1_\s\subset \Ot'_\s$ the Banach space of functions whose first derivatives are bounded on $D_\s$, with the norm $|g|_\s+\sum_j|\d_{q_j}g|_\s$; we put $\Ot^1_{\s,0}:=\Ot^1_\s\cap\Ot'_{\s,0}$.

Adding a constant to a Hamiltonian does not change its flow and, since we are looking for invariant tori, it suffices to know Hamiltonians modulo $I^2$. We therefore consider the quotient spaces
\[Z_\s:=\Ot_\s/(I^2+\CM) .\]
An element of $Z_\s$ is represented by a unique function of the form $z_0(q)+(z_1(q)|p)$ with $\langle z_0\rangle=0$, so that $Z_\s\cong \Ot'_{\s,0}\times(\Ot'_\s)^d$. From now on, we identify elements of $Z_\s$ with functions of this form. To lighten notation, for $g\in\Ot_\s$ we still denote by $g$ its class in $Z_\s$. We put $Z:=\bigcup_\s Z_\s$. For complex parameters, we work in the complexifications of these spaces.

\subsection{Symplectic changes of variables}
A symplectomorphism of $T^*\TM^d$ defined near the zero section and preserving the fibration is obtained by composing a diffeomorphism of $\TM^d$ with a translation along the fibres. If moreover it is tangent to the identity and the translation is by an exact $1$-form, it is of the form
\[\psi_u:A_{\s}\to T^*\TM^d\otimes\CM,\quad (q,p)\mapsto\bigl(q+v(q),\,(\mathrm{Id}+\d_qv(q))^{-T}(p+\d_qS(q))\bigr),\]
with $u=(S,v)\in \Ot^1_\s\times(\Ot^1_\s)^d$.

\subsection{The homological equation}
Let $B\subset\CM^k$ be the open unit ball. We consider a holomorphic map
\[H:B\to \Ot_r,\quad\mu\mapsto H_\mu,\] real for real $\mu$, such that $H_0\equiv(\a|p)\pmod{I^2}$. We look for a symplectomorphism $\psi_u$ and a constant vector $\l\in\CM^d$ such that
\[\bigl(H_\mu-(\l|p)\bigr)\circ\psi_u=(\a|p)\quad\text{in }Z.\]
The torus $\psi_u(T_0)$ is then an invariant torus with frequency $\a$ of the modified Hamiltonian $H_\mu-(\l|p)$; the term $(\l|p)$ is Arnold's counter term.

Consider the Kolmogorov chain
\[X_\s:=\CM^d\times \Ot^1_{\s,0}\times(\Ot^1_{\s,0})^d,\qquad x=(\l,u),\quad u=(S,v),\qquad \s\in\,]0,r/4].\]
The number $r$ is fixed once and for all: the $H_\mu$ are holomorphic on $A_r$. Fix $\e>0$ such that
\[\psi_u(A_\s)\subset A_r\quad\text{for all }\s\in\,]0,r/4]\text{ and all }u\text{ with }|u|_\s<\e,\]
where $|u|_\s$ is the norm of $u=(S,v)$ in $\Ot^1_\s\times(\Ot^1_\s)^d$. Put $X:=\bigcup_\s X_\s$, where $X_\s$ has the normalised norm
\[|x|_\s:=\max(|\l|,\e^{-1}|u|_\s),\]
and $W:=\{x\in X\;|\;\exists\s,\ |x|_\s<1\}$.
Our problem is to find the zeros of the map
\[f:B\times W\to Z,\quad(\mu,x)\mapsto\bigl(H_\mu-(\l|p)\bigr)\circ\psi_u-(\a|p).\]

Applying Theorem~\ref{T::Zehnder} is rather tedious, but it has been done in the literature quoted above (without making it more digestible). In the present case we take $E=\CM^k$ (constant chain), $F=(X_\s)$, $G=(Z_\s)$, $U=B$, and the map $f$ defined above. By the Cauchy inequalities, $f$ is $C^2$-local with local factor $C(\s-\s')^{-2}$, and a direct computation shows that the derivative of $f$ is given, for $\delta x=(\delta\l,\delta S,\delta v)\in X_\s$, by
\[D_xf(\mu,x)\,\delta x=\{h,G_{\mu,x}\}-(\delta\l|A\,p+b),\]
where $\{\cdot,\cdot\}$ denotes the Poisson bracket, $A:=(\mathrm{Id}+\d_qv)^{-T}$, $b:=A\,\d_qS$,
\[h:=\delta S'+(\delta v'|p),\qquad \delta v':=(\mathrm{Id}+\d_qv)^{-1}\delta v,\quad \delta S':=(\delta v'|\d_qS)-\delta S,\]
and
\[G_{\mu,x}:=\bigl(H_\mu-(\l|p)\bigr)\circ\psi_u\equiv(\a|p)+f(\mu,x)+(Q\,p|p)\pmod{I^3+\CM},\]
where $Q:D_\s\to\CM^{d\times d}$ is a holomorphic map with values in symmetric matrices.

\subsection{Construction of the quasi-inverse}\label{S::qi}
By the formula for the derivative and the expansion of $G_{\mu,x}$, the equation $D_xf(\mu,x)\,\delta x=z$, $z\in Z_\s$, reads
\[\{h,(\a|p)+f(\mu,x)+(Q\,p|p)\}-(\delta\l|A\,p+b)=z .\]
We do not solve this equation: we approximate it by neglecting the term $\{h,f(\mu,x)\}$. We take as unknown $y:=(\delta\l,\delta S',\delta v')$ in the Banach space
\[Y_\s:=\CM^d\times \Ot'_{\s,0}\times(\Ot'_{\s,0})^d,\]
and we thus consider the linear map
\[K:Y_\s\to Z_{\s'},\quad y\mapsto\{h,(\a|p)+(Q\,p|p)\}-(\delta\l|A\,p+b),\qquad\s'<\s .\]
The \emph{equation}
$(\star)\qquad K(y)=z$
is an approximation of the homological equation $D_xf(\mu,x)\,\delta x=z$. We go back from $y$ to $\delta x=(\delta\l,\delta S,\delta v)$ by inverting the formulas defining $\delta v'$ and $\delta S'$. The condition $\langle\delta v'\rangle=0$ does not imply $\langle\delta v\rangle=0$; we correct this afterwards. For $y=(\delta\l,\delta S',w)$, put
\[m:=\bigl\langle(\mathrm{Id}+\d_qv)\,w\bigr\rangle,\ \ \delta v:=(\mathrm{Id}+\d_qv)(w-m),\ \ \delta S:=(w-m|\d_qS)-\delta S'-\bigl\langle(w-m|\d_qS)-\delta S'\bigr\rangle .\]
Since $\langle\d_qv\rangle=0$, we have $\langle\delta v\rangle=\langle\delta S\rangle=0$. This change modifies $h$ by $-(m|p)$ and a constant, whose bracket with $(\a|p)+(Q\,p|p)$ vanishes modulo $I^2$; hence the term $\{h,(\a|p)+(Q\,p|p)\}$ is unchanged.

To solve this equation, we use the method already used in~\cite{HNF}. The principal part of $K$,
\[K_0:Y_\s\to Z_{\s'},\quad y\mapsto\{h,(\a|p)\}-(\delta\l|p)=-\d_\a\delta S'-(\d_\a\delta v'+\delta\l\,|\,p),\]
where $\d_\a:=\sum_i\a_i\d_{q_i}$, is diagonal and invertible in the Fourier basis. Since $\a$ is Diophantine, a direct estimate of the Fourier coefficients shows that its inverse $L$ satisfies
\[|Lz|_{\s'}\le C(\s-\s')^{-\tau-d}|z|_\s,\qquad z\in Z_\s,\ \s'<\s .\]

We can therefore write
\[K=K_0+P+R\circ\pi,\]
where
\[P:Y_\s\to Z_{\s'},\ y\mapsto-2(Q\,\d_q\delta S'\,|\,p),\qquad R:\CM^d\to Z_\s,\ c\mapsto-\bigl(c\,|\,(A-\mathrm{Id})\,p+b\bigr),\]
and $\pi:Y_\s\to\CM^d$, $y\mapsto\delta\l$, is the projection onto the $\CM^d$ component. The exact form of these two maps matters little; it suffices to note that $PL$ is nilpotent, $(PL)^2=0$, since $P$ takes values in the part linear in $p$ and depends only on $\delta S'$, and that $R\circ\pi$ has finite rank, of the size of $x$. Since
\[K\,L=\mathrm{Id}+(P+R\circ\pi)\,L,\]
the map $\mathrm{Id}+(P+R\circ\pi)L$ is inverted by a Neumann series: the nilpotent part gives only finitely many terms, and the finite rank part reduces to the inversion of a $d\times d$ matrix. Finite rank alone does not make this matrix uniformly close to the identity, because $L$ loses width. We solve the component constant in $p$ for $\delta S'$ in terms of $\delta\l$, then take the mean of the component linear in $p$: this directly gives the $d\times d$ system in $\delta\l$. Restricting the chain to widths $\s\ge\s_*>0$, its coefficients are estimated with a fixed loss of width and, after decreasing $\e$, the matrix is uniformly close to the identity.
We put
\[j:Z_\s\to X_{\s'},\quad z\mapsto(\delta\l,\delta S,\delta v),\qquad\s'<\s,\]
where $(\delta\l,\delta S',w):=L\bigl(\mathrm{Id}+(P+R\circ\pi)L\bigr)^{-1}z$ and $\delta S$, $\delta v$ are given by the formulas above. Since $K\,L\bigl(\mathrm{Id}+(P+R\circ\pi)L\bigr)^{-1}=\mathrm{Id}$, $j(z)$ solves the approximate homological equation $(\star)$.
By construction, $z-D_xf(\mu,x)\,j(z)=-\{h,f(\mu,x)\}$; by the Cauchy inequalities, $j$ is therefore a quasi-inverse of $D_xf(\mu,x)$ and Zehnder's theorem applies.

\section{Proof of the isochronous tori theorem}
Denote by $\tau_c:(q,p)\mapsto(q,c+p)$ the translation by $c\in\CM^d$ and put $H_c:=H\circ\tau_c$. By the previous section, applied with $\mu=c$, the equation
\[(\ast\ast)\qquad\bigl(H_c-(\l|p)\bigr)\circ\psi_u=(\a|p)\ \text{ in }Z,\]
with unknowns $\l\in\CM^d$ and $u$, admits an analytic solution $(\l(c),u(c))$ vanishing at $c=0$. We have to show that $\l(tn)=0$. Since $t\mapsto\l(tn)$ is analytic, it suffices to show this formally.

Put
\[\l(tn)=\sum_{m\ge0}\l_mt^m,\ \ u(tn)=\sum_{m\ge0}u_mt^m,\]
with $\l_m\in\RM^d$ and $x_m:=(\l_m,u_m)\in X$, and expand equation $(\ast\ast)$ in powers of $t$. At order zero, $x_0=0$. At order $m\ge1$, we get $D_xf(0,0)\,x_m=z_m$, where $z_m$ depends only on $x_0,\dots,x_{m-1}$. Since $D_xf(0,0)$ is injective, the sequence $(x_m)$ is entirely determined by $x_0$: the formal solution of $(\ast\ast)$ along the line, vanishing at $t=0$, is unique. It therefore suffices to exhibit one with $\l=0$.

Let $\widehat\psi$ be the Birkhoff transformation, $H\circ\widehat\psi=B$; since $H\equiv(\a|p)\pmod{I^2}$, it can be chosen equal to the identity on $T_0$. For the formal symplectomorphism $\widehat\psi_t:=\tau_{tn}^{-1}\circ\widehat\psi\circ\tau_{tn}$, we have
\[H_{tn}\circ\widehat\psi_t=B(tn+p)\equiv\bigl(\b(tn)\,|\,p\bigr)=(\a|p)\pmod{I^2+\CM}.\]
For $\theta:=p\,dq$, the closed form $\widehat\psi^*\theta-\theta$ has zero periods, since $\widehat\psi$ fixes $T_0$; since $\tau_c^*\theta-\theta=(c|dq)$, conjugation by $\tau_{tn}$ preserves this property. Hence $\widehat\psi_t(T_0)$ is the graph of an exact $1$-form, and $\widehat\psi_t$ can be written $\psi_{\widehat u(t)}\circ\rho_t\circ\chi_t$, with $\widehat u(t)\in t\bigl(\Ot^1_{\s,0}\times(\Ot^1_{\s,0})^d\bigr)[[t]]$, $\rho_t:(q,p)\mapsto(q+a(t),p)$, $a(t)\in t\RM[[t]]^d$, and $\chi_t$ equal to the identity on $T_0$, hence of the form $(q,p)\mapsto(q+O(p),p+O(p^2))$. Since $(\a|p)\circ\rho_t=(\a|p)$ and $(\a|p)\circ\chi_t^{-1}\equiv(\a|p)\pmod{I^2}$, we get
\[H_{tn}\circ\psi_{\widehat u(t)}=(\a|p)\ \text{ in }Z[[t]] .\]
Thus $(0,\widehat u(t))$ is the formal solution of $(\ast\ast)$ along the line, and $\l(tn)=0$.

The torus $T_t:=\tau_{tn}\bigl(\psi_{u(tn)}(T_0)\bigr)$ is therefore an invariant torus of $H$ with frequency $\a$, close to $\{p=tn\}$. Its action class is $tn$; hence the tori $T_t$ are pairwise distinct. This proves the theorem.
\qed

\medskip
\emph{The proofs and computations were checked with the help of the artificial intelligences Claude (Anthropic) and ChatGPT (OpenAI).}

\bibliographystyle{plain}
\bibliography{master}
\end{document}


\begin{abstract} Le théorème KAM donne, sous l'hypothèse de non-dégénérescence de Rüssmann, un ensemble de mesure positive de tores invariants d'un système hamiltonien, stable par perturbation. C'est un théorème complexe et délicat. Le but de cette note est de montrer que, dans le cas dégénéré, l'existence de tores invariants voisins d'un tore invariant diophantien se démontre facilement en suivant le schéma classique introduit par Arnold et Moser pour la linéarisation des champs de vecteurs sur le tore.
\end{abstract}
\maketitle

\section*{Introduction}
Nous considérons l'espace cotangent au tore $T^*\TM^d$, muni des coordonnées de Darboux $(q,p)\in\TM^d\times\RM^d$ et de la forme symplectique $\sum_i dp_i\wedge dq_i$. Soit $I$ l'idéal engendré par $p_1,\dots,p_d$ dans l'anneau des germes analytiques réels le long de $T_0=\TM^d\times\{0\}$. Soit $H$ un tel germe, avec
\[H\equiv(\a|p)\pmod{I^2},\]
de sorte que $T_0$ est un tore invariant de fréquence $\a$. Nous avons noté $(\cdot|\cdot)$ le produit scalaire euclidien de $\RM^d$. Si le vecteur $\a\in\RM^d$ est \emph{diophantien}, c'est-à-dire s'il existe $\gamma,\tau>0$ tels que $|(k|\a)|\geq\gamma|k|^{-\tau}$ pour tout $k\in\mathbb Z^d\setminus\{0\}$, alors $H$ admet une forme normale de Birkhoff : il existe une application symplectique $\widehat\psi$, définie dans le voisinage formel de la section nulle $\{p=0\}$, et une unique série formelle $B=B(p)$ telles que $H\circ\widehat\psi=B$. Le gradient $\b$ de $B$ est appelé l'\emph{application fréquence formelle}.

Posons $V:=\mathrm{Vect}\{\d^J\b(0),\ J\neq0\}\subset\RM^d$. Nous dirons que le système est \emph{dégénéré} si $V\neq\RM^d$. Dans ce cas, pour $n\in V^\perp$, la fonction $B(p)-(\a|p)$ ne dépend que de la projection orthogonale de $p$ sur $V$, donc $\b(tn)=\b(0)=\a$ : le système est isochrone le long de la droite $\RM n$. Dans cette note, nous montrons le théorème suivant.
\begin{theo} Si le système est dégénéré, alors, pour tout $n\in V^\perp\setminus\{0\}$, il existe $\e>0$ et une famille analytique réelle de tores invariants lagrangiens $(T_t)_{|t|<\e}$ de fréquence $\a$, avec $T_t$ proche de $\{p=tn\}$.
\end{theo}
Si le système n'est pas dégénéré, le théorème KAM dans la version donnée par Rüssmann affirme que le tore $T_0$ est accumulé par des tores invariants dont la réunion est de mesure positive~\cite{Russmann_degeneracy}. En combinant ces deux résultats, on obtient donc qu'un tore invariant diophantien n'est jamais isolé.

Dans sa note originale, Kolmogorov montrait l'existence d'une famille isochrone sous des conditions de non-dégénérescence~\cite{Kolmogorov_KAM}. Deux idées rendent cette hypothèse inutile et seront utilisées dans la démonstration :
\begin{enumerate}[{\rm 1)}]
\item l'introduction par Arnold d'un contre-terme~\cite{Arnold1961} ;
\item la découverte par Moser que, pour les systèmes isochrones, la méthode de Newton converge~\cite{Moser_Pisa_2}.
\end{enumerate}

\section*{Remarques historiques}
Dans un article soumis en 2010 au Bulletin de la Société Mathématique de France, le premier auteur énonçait, comme un fait évident, que le théorème de Kolmogorov s'étend aux familles isochrones~\cite[Proposition 2]{EVE}. En 2013, Eliasson, Fayad et Krikorian annoncent le même résultat dans une prépublication~\cite{EFK_arxiv}. Il y est déduit d'une proposition~\cite[Proposition 4.2]{EFK_arxiv} dont le point essentiel pour le cas dégénéré, l'holomorphie du contre-terme en les paramètres, est présenté comme évident. Dans l'article publié en 2015~\cite[Théorèmes A, B]{eliasson2015around}, la preuve de cette proposition n'est plus qu'esquissée : ``the complete proof will be given elsewhere''~\cite[section~8]{eliasson2015around}. À notre connaissance, elle n'a jamais paru. Dans cette note, nous montrons que ce théorème, même s'il n'était pas formellement contenu dans la littérature, est une variante simple de résultats qui le sont. Nous ne revendiquons donc ici aucune originalité : les arguments de la preuve sont tout à fait classiques et bien connus des spécialistes~\cite{Kolmogorov_KAM,Arnold_KAM,Moser_Pisa_2,Zehnder_implicit,Zehnder_implicit2,Bost_KAM,Fejoz_KAM}.

\section{Réduction à un théorème de fonctions implicites}
\subsection{\'Enoncé du théorème}
Nous formulons le théorème des fonctions implicites de Zehnder~\cite{Zehnder1974implicit,Zehnder_implicit,Zehnder_implicit2} dans le langage des chaînes de Kolmogorov. Une famille décroissante $(E_t)_{t>0}$ d'espaces de Banach contenus dans un espace localement convexe $E$ est une \emph{chaîne de Kolmogorov} si les inclusions $E_t\subset E_s$, $s<t$, sont de norme $\le1$ et si $E=\bigcup_tE_t$. Une application $f:E\to F$ entre chaînes de Kolmogorov est \emph{locale} si $f(E_t)\subset F_s$ pour $s<t$ et s'il existe un \emph{facteur local} $M(s,t)=Cs^{-a}(t-s)^{-b}$, $a,b\ge0$, tel que $|f(x)|_s\le M(s,t)(1+|x|_t)$ ; pour une application linéaire en $\xi$, on demande $|f(x,\xi)|_s\le M(s,t)(1+|x|_t)|\xi|_t$. Elle est \emph{$C^2$-locale} si ses deux premières dérivées sont locales.

Soient $E,F,G$ des chaînes de Kolmogorov, $U=\{\mu\in E:\exists t,\ |\mu|_t<1\}$, $W=\{x\in F:\exists t,\ |x|_t<1\}$, et $f:U\times W\to G$ une application telle que $f(0,0)=0$. Un \emph{quasi-inverse} de $D_xf$ est une application locale $L:U\times W\times G\to F$, linéaire en la dernière variable, telle que, pour un facteur local $M$,
\[|z-D_xf(\mu,x)\,L(\mu,x)z|_s\le M(s,t)\,|z|_t\,|f(\mu,x)|_t .\]
\begin{theorem}[{\cite[Theorem 1.8]{Fpoint}}]\label{T::Zehnder} Si $f$ est $C^2$-locale et si $D_xf$ admet un quasi-inverse, il existe un voisinage $U'\subset U$ de $0$ et une application $g:U'\to F$ telle que $f(\mu,g(\mu))=0$.
\end{theorem}
La solution est la limite des itérés de Newton $x_{n+1}=x_n-L(\mu,x_n)f(\mu,x_n)$, $x_0=0$, qui convergent uniformément en $\mu$ ; par conséquent, si $f$ et $L$ sont holomorphes en $\mu$, il en est de même de $g$.

\subsection{Espaces de fonctions}
Les ensembles
\[A_\s:=\{(q,p)\in T^*\TM^d\otimes\CM\;|\;|\mathrm{Im}\,q_j|<\s,\ |p_j|<\s\},\qquad\s>0,\]
forment un système fondamental de voisinages complexes de la section nulle $T_0$. Nous notons $\Ot_\s$ l'espace de Banach des fonctions holomorphes réelles bornées sur $A_\s$, muni de la norme du sup. La réunion $\Ot:=\bigcup_\s \Ot_\s$ est l'espace des germes analytiques réels le long de $T_0$ ; c'est un espace $LB$. De la même manière, les fonctions analytiques sur le tore forment la réunion des espaces de Banach $\Ot'_\s$ des fonctions holomorphes réelles bornées sur
\[D_\s:=\{q\in\TM^d\otimes\CM\;|\;|\mathrm{Im}\,q_j|<\s\}.\]
Nous notons $\langle g\rangle$ la valeur moyenne d'une fonction $g\in \Ot'_\s$ sur le tore réel, $\Ot'_{\s,0}\subset \Ot'_\s$ le sous-espace des fonctions de moyenne nulle, et $\Ot^1_\s\subset \Ot'_\s$ l'espace de Banach des fonctions dont les dérivées premières sont bornées sur $D_\s$, muni de la norme $|g|_\s+\sum_j|\d_{q_j}g|_\s$ ; nous posons $\Ot^1_{\s,0}:=\Ot^1_\s\cap\Ot'_{\s,0}$.

Ajouter une constante à un hamiltonien ne change pas son flot et, comme nous cherchons des tores invariants, il suffit de connaître les hamiltoniens modulo $I^2$. Nous considérons donc les espaces quotients
\[Z_\s:=\Ot_\s/(I^2+\CM) .\]
Un élément de $Z_\s$ est représenté par une unique fonction de la forme $z_0(q)+(z_1(q)|p)$ avec $\langle z_0\rangle=0$, de sorte que $Z_\s\cong \Ot'_{\s,0}\times(\Ot'_\s)^d$. Dans toute la suite, nous identifions les éléments de $Z_\s$ aux fonctions de cette forme. Pour alléger les notations, pour un élément $g$ de $\Ot_\s$, nous noterons encore $g$ sa classe dans $Z_\s$. Nous posons $Z:=\bigcup_\s Z_\s$. Pour des paramètres complexes, nous travaillons dans les complexifiés de ces espaces.

\subsection{Changements de variables symplectiques}
Un symplectomorphisme de $T^*\TM^d$ défini au voisinage de la section nulle et qui préserve la fibration est obtenu en composant un difféomorphisme de $\TM^d$ et une translation le long des fibres. De plus, s'il est tangent à l'identité et si la translation se fait par une $1$-forme exacte, il est de la forme
\[\psi_u:A_{\s}\to T^*\TM^d\otimes\CM,\quad (q,p)\mapsto\bigl(q+v(q),\,(\mathrm{Id}+\d_qv(q))^{-T}(p+\d_qS(q))\bigr),\]
avec $u=(S,v)\in \Ot^1_\s\times(\Ot^1_\s)^d$.

\subsection{L'équation homologique}
Soit $B\subset\CM^k$ la boule unité ouverte. Nous considérons une application holomorphe
\[H:B\to \Ot_r,\quad\mu\mapsto H_\mu,\] réelle pour $\mu$ réel, telle que $H_0\equiv(\a|p)\pmod{I^2}$. Nous cherchons un symplectomorphisme $\psi_u$ et un vecteur constant $\l\in\CM^d$ tels que
\[\bigl(H_\mu-(\l|p)\bigr)\circ\psi_u=(\a|p)\quad\text{dans }Z.\]
Le tore $\psi_u(T_0)$ est alors un tore invariant de fréquence $\a$ du hamiltonien modifié $H_\mu-(\l|p)$ ; le terme $(\l|p)$ est le contre-terme d'Arnold.

Considérons la chaîne de Kolmogorov
\[X_\s:=\CM^d\times \Ot^1_{\s,0}\times(\Ot^1_{\s,0})^d,\qquad x=(\l,u),\quad u=(S,v),\qquad \s\in\,]0,r/4].\]
Le nombre $r$ est fixé une fois pour toutes : les $H_\mu$ sont holomorphes sur $A_r$. Fixons $\e>0$ tel que
\[\psi_u(A_\s)\subset A_r\quad\text{pour tout }\s\in\,]0,r/4]\text{ et tout }u\text{ tel que }|u|_\s<\e,\]
où $|u|_\s$ est la norme de $u=(S,v)$ dans $\Ot^1_\s\times(\Ot^1_\s)^d$. Posons $X:=\bigcup_\s X_\s$, où $X_\s$ est muni de la norme normalisée
\[|x|_\s:=\max(|\l|,\e^{-1}|u|_\s),\]
et $W:=\{x\in X\;|\;\exists\s,\ |x|_\s<1\}$.
Notre problème est de trouver les zéros de l'application
\[f:B\times W\to Z,\quad(\mu,x)\mapsto\bigl(H_\mu-(\l|p)\bigr)\circ\psi_u-(\a|p).\]

Appliquer le théorème~\ref{T::Zehnder} est assez pénible mais il a été effectué dans la littérature citée précédemment (sans que cela le rende plus digeste pour autant). Dans le cas présent nous prenons $E=\CM^k$ (chaîne constante), $F=(X_\s)$, $G=(Z_\s)$, $U=B$, et avec l'application $f$ définie ci-dessus. D'après les inégalités de Cauchy, l'application $f$ est $C^2$-locale, de facteur local $C(\s-\s')^{-2}$, et un calcul direct montre que la dérivée de $f$ est donnée, pour $\delta x=(\delta\l,\delta S,\delta v)\in X_\s$, par
\[D_xf(\mu,x)\,\delta x=\{h,G_{\mu,x}\}-(\delta\l|A\,p+b),\]
où $\{\cdot,\cdot\}$ désigne le crochet de Poisson, $A:=(\mathrm{Id}+\d_qv)^{-T}$, $b:=A\,\d_qS$,
\[h:=\delta S'+(\delta v'|p),\qquad \delta v':=(\mathrm{Id}+\d_qv)^{-1}\delta v,\quad \delta S':=(\delta v'|\d_qS)-\delta S,\]
et
\[G_{\mu,x}:=\bigl(H_\mu-(\l|p)\bigr)\circ\psi_u\equiv(\a|p)+f(\mu,x)+(Q\,p|p)\pmod{I^3+\CM},\]
où $Q:D_\s\to\CM^{d\times d}$ est une application holomorphe à valeurs dans les matrices symétriques.
\subsection{Construction du quasi-inverse}\label{S::qi}
D'après la formule de la dérivée et le développement de $G_{\mu,x}$, l'équation $D_xf(\mu,x)\,\delta x=z$, $z\in Z_\s$, s'écrit
\[\{h,(\a|p)+f(\mu,x)+(Q\,p|p)\}-(\delta\l|A\,p+b)=z .\]
Nous ne résolvons pas cette équation : nous l'approchons en négligeant le terme $\{h,f(\mu,x)\}$. Nous prenons pour inconnue $y:=(\delta\l,\delta S',\delta v')$ dans l'espace de Banach
\[Y_\s:=\CM^d\times \Ot'_{\s,0}\times(\Ot'_{\s,0})^d,\]
et nous considérons ainsi l'application linéaire
\[K:Y_\s\to Z_{\s'},\quad y\mapsto\{h,(\a|p)+(Q\,p|p)\}-(\delta\l|A\,p+b),\qquad\s'<\s .\]
L'\emph{équation }
$(\star)\qquad K(y)=z$
est une approximation de l'équation homologique $D_xf(\mu,x)\,\delta x=z$. On revient de $y$ à $\delta x=(\delta\l,\delta S,\delta v)$ en inversant les formules qui définissent $\delta v'$ et $\delta S'$. La condition $\langle\delta v'\rangle=0$ n'entraîne pas $\langle\delta v\rangle=0$ ; on corrige après coup. Pour $y=(\delta\l,\delta S',w)$, posons
\[m:=\bigl\langle(\mathrm{Id}+\d_qv)\,w\bigr\rangle,\ \ \delta v:=(\mathrm{Id}+\d_qv)(w-m),\ \ \delta S:=(w-m|\d_qS)-\delta S'-\bigl\langle(w-m|\d_qS)-\delta S'\bigr\rangle .\]
Comme $\langle\d_qv\rangle=0$, on a $\langle\delta v\rangle=\langle\delta S\rangle=0$. Ce changement modifie $h$ par $-(m|p)$ et une constante, dont le crochet avec $(\a|p)+(Q\,p|p)$ est nul modulo $I^2$ ; le terme $\{h,(\a|p)+(Q\,p|p)\}$ n'est donc pas modifié.

Pour résoudre cette équation, nous utilisons la méthode déjà employée dans~\cite{HNF}. La partie principale de $K$,
\[K_0:Y_\s\to Z_{\s'},\quad y\mapsto\{h,(\a|p)\}-(\delta\l|p)=-\d_\a\delta S'-(\d_\a\delta v'+\delta\l\,|\,p),\]
où $\d_\a:=\sum_i\a_i\d_{q_i}$, est diagonale et inversible dans la base de Fourier. Comme $\a$ est diophantien, une majoration directe des coefficients de Fourier montre que son inverse $L$ vérifie
\[|Lz|_{\s'}\le C(\s-\s')^{-\tau-d}|z|_\s,\qquad z\in Z_\s,\ \s'<\s .\]

On peut donc écrire
\[K=K_0+P+R\circ\pi,\]
où
\[P:Y_\s\to Z_{\s'},\ y\mapsto-2(Q\,\d_q\delta S'\,|\,p),\qquad R:\CM^d\to Z_\s,\ c\mapsto-\bigl(c\,|\,(A-\mathrm{Id})\,p+b\bigr),\]
et où $\pi:Y_\s\to\CM^d$, $y\mapsto\delta\l$, est la projection sur la composante $\CM^d$. La forme exacte de ces deux applications a peu d'importance ; il suffit de noter que $PL$ est nilpotent, $(PL)^2=0$, puisque $P$ est à valeurs dans la partie linéaire en $p$ et ne dépend que de $\delta S'$, et que $R\circ\pi$ est de rang fini et de la taille de $x$. Comme
\[K\,L=\mathrm{Id}+(P+R\circ\pi)\,L,\]
l'application $\mathrm{Id}+(P+R\circ\pi)L$ s'inverse par une série de Neumann : la partie nilpotente ne donne qu'un nombre fini de termes, et la partie de rang fini se réduit à l'inversion d'une matrice de taille $d$. Le rang fini ne suffit pas à rendre cette matrice uniformément proche de l'identité, car $L$ fait perdre de la largeur. On résout la composante constante en $p$ pour $\delta S'$ en fonction de $\delta\l$, puis on prend la moyenne de la composante linéaire en $p$ : on obtient directement le système de taille $d$ en $\delta\l$. En restreignant la chaîne aux largeurs $\s\ge\s_*>0$, on estime ses coefficients avec une perte de largeur fixe, et, quitte à diminuer $\e$, la matrice est uniformément proche de l'identité.
Nous posons
\[j:Z_\s\to X_{\s'},\quad z\mapsto(\delta\l,\delta S,\delta v),\qquad\s'<\s,\]
où $(\delta\l,\delta S',w):=L\bigl(\mathrm{Id}+(P+R\circ\pi)L\bigr)^{-1}z$ et où $\delta S$, $\delta v$ sont donnés par les formules ci-dessus. Comme $K\,L\bigl(\mathrm{Id}+(P+R\circ\pi)L\bigr)^{-1}=\mathrm{Id}$, $j(z)$ est solution de l'équation homologique approchée $(\star)$.
Par construction, $z-D_xf(\mu,x)\,j(z)=-\{h,f(\mu,x)\}$ ; d'après les inégalités de Cauchy, $j$ est donc un quasi-inverse de $D_xf(\mu,x)$ et le théorème de Zehnder s'applique.

\section{Démonstration du théorème des tores isochrones}
Notons $\tau_c:(q,p)\mapsto(q,c+p)$ la translation par $c\in\CM^d$ et posons $H_c:=H\circ\tau_c$. D'après la section précédente, appliquée avec $\mu=c$, l'équation
\[(\ast\ast)\qquad\bigl(H_c-(\l|p)\bigr)\circ\psi_u=(\a|p)\ \text{ dans }Z,\]
d'inconnues $\l\in\CM^d$ et $u$, admet une solution analytique $(\l(c),u(c))$ s'annulant en $c=0$. Il s'agit de montrer que $\l(tn)=0$. Comme $t\mapsto\l(tn)$ est analytique, il suffit de le montrer formellement.

Posons
\[\l(tn)=\sum_{m\ge0}\l_mt^m,\ \ u(tn)=\sum_{m\ge0}u_mt^m,\]
avec $\l_m\in\RM^d$ et $x_m:=(\l_m,u_m)\in X$, et développons l'équation $(\ast\ast)$ en puissances de $t$. À l'ordre zéro, $x_0=0$. À l'ordre $m\ge1$, on obtient $D_xf(0,0)\,x_m=z_m$, où $z_m$ ne dépend que de $x_0,\dots,x_{m-1}$. Comme $D_xf(0,0)$ est injective, la suite $(x_m)$ est entièrement déterminée par $x_0$ : la solution formelle de $(\ast\ast)$ le long de la droite, nulle en $t=0$, est unique. Il suffit donc d'en exhiber une avec $\l=0$.

Soit $\widehat\psi$ la transformation de Birkhoff, $H\circ\widehat\psi=B$ ; comme $H\equiv(\a|p)\pmod{I^2}$, on peut la choisir égale à l'identité sur $T_0$. Pour le symplectomorphisme formel $\widehat\psi_t:=\tau_{tn}^{-1}\circ\widehat\psi\circ\tau_{tn}$, on a
\[H_{tn}\circ\widehat\psi_t=B(tn+p)\equiv\bigl(\b(tn)\,|\,p\bigr)=(\a|p)\pmod{I^2+\CM}.\]
Pour $\theta:=p\,dq$, la forme fermée $\widehat\psi^*\theta-\theta$ a des périodes nulles, puisque $\widehat\psi$ fixe $T_0$ ; comme $\tau_c^*\theta-\theta=(c|dq)$, la conjugaison par $\tau_{tn}$ préserve cette propriété. Ainsi $\widehat\psi_t(T_0)$ est le graphe d'une $1$-forme exacte, et $\widehat\psi_t$ s'écrit $\psi_{\widehat u(t)}\circ\rho_t\circ\chi_t$, avec $\widehat u(t)\in t\bigl(\Ot^1_{\s,0}\times(\Ot^1_{\s,0})^d\bigr)[[t]]$, $\rho_t:(q,p)\mapsto(q+a(t),p)$, $a(t)\in t\RM[[t]]^d$, et $\chi_t$ égal à l'identité sur $T_0$, donc de la forme $(q,p)\mapsto(q+O(p),p+O(p^2))$. Comme $(\a|p)\circ\rho_t=(\a|p)$ et $(\a|p)\circ\chi_t^{-1}\equiv(\a|p)\pmod{I^2}$, on obtient
\[H_{tn}\circ\psi_{\widehat u(t)}=(\a|p)\ \text{ dans }Z[[t]] .\]
Ainsi $(0,\widehat u(t))$ est la solution formelle de $(\ast\ast)$ le long de la droite, et $\l(tn)=0$.

Le tore $T_t:=\tau_{tn}\bigl(\psi_{u(tn)}(T_0)\bigr)$ est donc un tore invariant de $H$, de fréquence $\a$, proche de $\{p=tn\}$. Sa classe d'action est $tn$ ; les tores $T_t$ sont donc deux à deux distincts. Ceci démontre le théorème.
\qed

\medskip
\emph{Les démonstrations et les calculs ont été vérifiés à l'aide des intelligences artificielles Claude (Anthropic) et ChatGPT (OpenAI).}

\bibliographystyle{plain}
\bibliography{master}